\documentclass[11pt]{amsart}

\usepackage{amsmath,amssymb,amsthm,mathtools}
\usepackage[T1]{fontenc}
\usepackage{lmodern}
\usepackage[hmargin=1.15in,vmargin=1in,headsep=0.3in]{geometry}
\usepackage[colorlinks=true,linkcolor=blue,citecolor=blue,urlcolor=blue]{hyperref}

\newtheorem{theorem}{Theorem}
\newtheorem{lemma}[theorem]{Lemma}
\newtheorem{proposition}[theorem]{Proposition}
\newtheorem{conjecture}[theorem]{Conjecture}

\newcommand{\Q}{\mathbb{Q}}
\newcommand{\Z}{\mathbb{Z}}
\newcommand{\R}{\mathbb{R}}
\newcommand{\F}{\mathbb{F}}
\newcommand{\Adele}{\mathbb{A}}
\newcommand{\Af}{\mathbb{A}_f}
\newcommand{\Qbar}{\overline{\mathbb{Q}}}
\newcommand{\OO}{\mathcal{O}}
\newcommand{\HH}{\mathbb{H}}
\newcommand{\bigperp}{\mathop{\mathchoice{\vcenter{\hbox{\LARGE$\perp$}}}{\vcenter{\hbox{\large$\perp$}}}{\perp}{\perp}}\displaylimits}

\DeclareMathOperator{\Tr}{Tr}
\DeclareMathOperator{\disc}{disc}
\DeclareMathOperator{\End}{End}
\DeclareMathOperator{\Res}{Res}
\DeclareMathOperator{\Spin}{Spin}
\DeclareMathOperator{\SO}{SO}
\DeclareMathOperator{\SL}{SL}
\DeclareMathOperator{\Ad}{Ad}
\DeclareMathOperator{\Lie}{Lie}
\DeclareMathOperator{\Gal}{Gal}
\DeclareMathOperator{\sn}{sn}
\DeclareMathOperator{\cpl}{cpl}
\DeclareMathOperator{\mcpl}{mcpl}
\DeclareMathOperator{\lev}{lev}

\title[Symmetric integer matrices and quintic decidability]
{Symmetric integer matrices, semisimple adelic periods,
and decidability in degree five}

\author{Mahmoud Elgamal}
\email{mahmoud.120250329@ejust.edu.eg}

\date{\today}

\subjclass[2020]{11E12, 11E57, 11H55, 11R04, 20G30, 37A17}

\keywords{Integral symmetric matrices, totally real fields,
monogenic orders, unimodular lattices, adelic equidistribution,
spinor genus, Estes--Guralnick conjecture, decidability}

\begin{document}

\begin{abstract}
We show that, up to integer translation, all but finitely many monic totally real irreducible quintics $f$ have the property that $f^4$ is the characteristic polynomial of a symmetric integer matrix.
It follows that there is an algorithm that decides, given an integer polynomial $f$ of degree at most five, whether some power of $f$ is the characteristic polynomial of a symmetric integer matrix.
More generally, in every fixed degree we prove an analogous finiteness statement for orders in totally real primitive number fields.
The proof uses the effective equidistribution theorem for semisimple adelic periods of Einsiedler, Lindenstrauss, Mohammadi and Wieser.
\end{abstract}

\maketitle

\section{Introduction}

For a monic polynomial $f\in\Z[X]$, let
\[
S(f)=\bigl\{m\in\Z_{\geq 1}:\ \det(XI-A)=f(X)^m\text{ for some symmetric }A\in M_{m\deg f}(\Z)\bigr\}.
\]
We say that $f$ is \emph{realizable} if $S(f)\neq\varnothing$.
Since real symmetric matrices have real eigenvalues, a realizable polynomial is totally real.
If $f$ is irreducible, then $f$ is realizable if and only if $f$ is the minimal polynomial of a symmetric integer matrix.

\subsection*{Background}
Estes and Guralnick \cite{EG} conjectured in 1993 that every separable monic totally real polynomial in $\Z[X]$ is the minimal polynomial of a symmetric integer matrix, and proved this in degree at most four.
Dobrowolski \cite{Dob} disproved the conjecture by showing that minimal polynomials of symmetric integer matrices satisfy a discriminant bound.
McKee \cite{McKee} found counterexamples of degree six, and McKee and Yatsyna \cite{MY} found counterexamples in every degree at least six.
The quintic case is discussed in Yatsyna's thesis \cite{Yatsyna} and in \cite[Chapter~21]{MS}.

Problem~7 on Bukh's list of problems \cite{Bukh} asks whether there is an algorithm that, given an integer polynomial $f$, decides whether some symmetric integer matrix has characteristic polynomial equal to a positive power of $f$.
By the theorem of Estes and Guralnick, the answer is yes for polynomials of degree at most four.
We prove that the answer is yes in degree five as well.
We do not decide whether every totally real quintic is realizable; it suffices to show that at most finitely many of them, up to translation, are exceptional.

\subsection*{Results}
A number field $K$ is \emph{primitive} if there is no field $F$ with $\Q\subsetneq F\subsetneq K$; every field of prime degree is primitive.
An \emph{order} in $K$ is a subring $R\subset K$ containing $1$ that is a full $\Z$-lattice in $K$.
Let $d=[K:\Q]$.
An \emph{exact integral realization} of $R$ of multiplicity $m$ is a unital embedding $\eta\colon K\hookrightarrow M_{md}(\Q)$ whose image consists of symmetric matrices and which satisfies
\[
\eta(K)\cap M_{md}(\Z)=\eta(R).
\]
In particular, $\eta(R)$ consists of symmetric integer matrices.
The exactness condition is what allows us to handle nonmaximal orders.

\begin{theorem}\label{thm:orders}
Fix $d\geq 2$. Up to isomorphism,
\begin{enumerate}
\item all but finitely many orders in totally real primitive fields of degree $d$ have an exact integral realization of multiplicity eight, and
\item all but finitely many monogenic orders in totally real primitive fields of degree $d$ have an exact integral realization of multiplicity four.
\end{enumerate}
\end{theorem}

\begin{theorem}\label{thm:polys}
For every $d\geq2$ there is a constant $D_d$ such that $4\in S(f)$ for every monic totally real irreducible polynomial $f\in\Z[X]$ of degree $d$ whose roots generate a primitive field and whose discriminant exceeds $D_d$.
In particular, up to the substitutions $X\mapsto X+k$ with $k\in\Z$, all but finitely many monic totally real irreducible quintics $f$ satisfy $4\in S(f)$.
\end{theorem}

\begin{theorem}\label{thm:decide}
There is an algorithm that, given an integer polynomial $f$ of degree at most five, decides whether some power of $f$ is the characteristic polynomial of a symmetric integer matrix.
More generally, for every fixed $d$ there is such an algorithm for irreducible inputs of degree $d$ whose roots generate primitive fields; in particular, for all irreducible inputs of prime degree $d$.
\end{theorem}

The proof of Theorem~\ref{thm:decide} shows that the algorithm exists, but does not produce it: the algorithm consults a finite list of exceptional polynomials that we do not compute.
The primitivity assumption cannot simply be dropped; in Section~\ref{sec:remarks} we give infinitely many nonrealizable irreducible polynomials of degree twelve with discriminants tending to infinity.

\subsection*{Proof idea}
Let $R$ be an order in a totally real field $K$.
We construct an odd unimodular lattice $L$ in a positive-definite $K$-quadratic space of $K$-dimension $m$ ($m=8$ in general, $m=4$ for monogenic $R$) whose ring of scalar multipliers is exactly $R$.
After identifying the underlying rational quadratic space with $\Q^{md}$, we move $L$ to one of finitely many representatives of the odd unimodular genus.
The group $\Res_{K/\Q}\Spin(h)$ commutes with $K$, so its adelic orbit consists of lattices on which $R$ acts with the same multiplier ring.
When $K$ is primitive, this group is maximal among rational subgroups of the ambient special orthogonal group, and the theorem of Einsiedler, Lindenstrauss, Mohammadi and Wieser \cite{ELMW} implies that an orbit of large complexity contains the standard lattice $\Z^{md}$.
An orbit of bounded complexity has a Lie algebra of bounded height.
Since the field is recovered from the Lie algebra as its commutant, and the order is recovered by intersecting with an integral endomorphism ring, only finitely many orders can be exceptional.

\subsection*{Paper organization}
Section~\ref{sec:seeds} constructs the lattices $L$, and Section~\ref{sec:genus} collects facts about the odd unimodular genus.
In Section~\ref{sec:periods} we set up the adelic periods, and in Section~\ref{sec:maximality} we prove the maximality of $\Res_{K/\Q}\Spin(h)$.
Theorem~\ref{thm:orders} is proved in Section~\ref{sec:proof}, and Theorems~\ref{thm:polys} and~\ref{thm:decide} in Section~\ref{sec:polys}.
Section~\ref{sec:remarks} contains remarks and open problems.

\section{Lattices with a prescribed multiplier ring}\label{sec:seeds}

Throughout this section $K$ is a totally real field of degree $d$ and $R$ is an order in $K$.
Let $R^\vee=\{x\in K:\Tr_{K/\Q}(xR)\subseteq\Z\}$ be the trace dual of $R$, and for a prime $p$ let $K_p=K\otimes_\Q\Q_p$, $R_p=R\otimes_\Z\Z_p$, and let $R_p^\vee$ be the local trace dual.
If $(V,h)$ is a nondegenerate symmetric $K$-bilinear space, its trace form is $B=\Tr_{K/\Q}h$.
For a full lattice $L\subset V$ let
\[
L^\#=\{x\in V:B(x,L)\subseteq\Z\},
\qquad
\OO_K(L)=\{a\in K:aL\subseteq L\}.
\]
We call $\OO_K(L)$ the \emph{multiplier ring} of $L$; it need not be the maximal order.

\begin{lemma}\label{lem:rational-standard}
Let $\theta\in K$ be totally positive, let $m$ be a positive multiple of four, and let $h_\theta(x,y)=\theta\sum_{i=1}^m x_iy_i$ on $K^m$.
Then $(K^m,\Tr_{K/\Q}h_\theta)\simeq_\Q I_{md}$.
\end{lemma}

\begin{proof}
The form $(x,y)\mapsto\Tr_{K/\Q}(\theta xy)$ on $K$ is positive definite, so it diagonalizes over $\Q$ as $\langle a_1,\dots,a_d\rangle$ with $a_i\in\Q_{>0}$, and hence $\Tr_{K/\Q}h_\theta\simeq\bigperp_i a_iI_m$.
Every positive rational $a$ is a sum of four rational squares (write $a=u/v$, write $uv$ as a sum of four integer squares, and divide by $v^2$), and left multiplication by a rational quaternion of norm $a$ gives $P\in GL_4(\Q)$ with $P^TP=aI_4$.
Thus $aI_4\simeq_\Q I_4$, and so $a_iI_m\simeq_\Q I_m$ for every $i$.
\end{proof}

Let $\HH$ denote the hyperbolic plane.

\begin{lemma}\label{lem:local-forms}
Let $F$ be a non-archimedean completion of a number field.
Then $I_8\simeq\HH^{\perp4}$ over $F$.
If $F$ is non-dyadic, then $\theta I_4\simeq\HH^{\perp2}$ over $F$ for every $\theta\in F^\times$.
\end{lemma}

\begin{proof}
Over $F$, nondegenerate quadratic forms are classified by dimension, determinant square class and Hasse invariant \cite{OMeara}.
The forms $I_8$ and $\HH^{\perp4}$ have trivial determinant class, and their Hasse invariants are $1$ and $(-1,-1)_F^{6}=1$.
The forms $\theta I_4$ and $\HH^{\perp2}$ have trivial determinant class, and their Hasse invariants are $(\theta,\theta)_F^{6}=1$ and $(-1,-1)_F$; the latter equals $1$ when $F$ is non-dyadic.
\end{proof}

\begin{lemma}\label{lem:patching}
Let $(V,B)$ be a nondegenerate rational bilinear space, and for every prime $p$ let $L_p\subset V\otimes\Q_p$ be a full $\Z_p$-lattice, such that $L_p$ is the completion of a fixed global lattice for all but finitely many $p$.
Then $L=V\cap\prod_pL_p$ is a full lattice with $L\otimes\Z_p=L_p$ for all $p$.
If all $L_p$ are self-dual, then so is $L$, and if all $L_p$ are $R_p$-stable for an order $R$ acting on $V$, then $L$ is $R$-stable.
\end{lemma}

\begin{proof}
Choose a lattice $M$ and an integer $D\geq1$ with $DM_p\subseteq L_p\subseteq D^{-1}M_p$ for all $p$.
By the Chinese remainder theorem there is a unique subgroup of $D^{-1}M/DM$ with the prescribed primary components, and $L$ is its preimage.
Since duality and stability commute with localization, the remaining assertions follow.
\end{proof}

\begin{proposition}\label{prop:seed8}
For every order $R$ in a totally real field $K$ there is an odd positive-definite unimodular lattice $L$ in $V=K^8$, with $h(x,y)=\sum_{i=1}^8x_iy_i$ and $B=\Tr_{K/\Q}h$, such that $\OO_K(L)=R$.
\end{proposition}

\begin{proof}
By Lemma~\ref{lem:local-forms}, $V$ is hyperbolic at every finite place.
At an odd prime $p$, choose hyperbolic pairs $e_j,f_j$ ($1\leq j\leq4$) over $K_p$, with $h(e_j,e_j)=h(f_j,f_j)=0$ and $h(e_j,f_j)=1$, and let
\[
L_p=\bigperp_{j=1}^4\left(R_pe_j\oplus R_p^\vee f_j\right).
\]
Since the trace pairing puts $R_p$ and $R_p^\vee$ in duality, $L_p$ is self-dual, and since $R_p^\vee$ is an $R_p$-module, $L_p$ is $R_p$-stable.
Conversely, if $a\in K_p$ preserves $L_p$, then looking at the first coordinate gives $aR_p\subseteq R_p$, so $a\in R_p$.
For almost all $p$ the order is maximal at $p$ and the different is a unit, and we take $L_p=\OO_{K,p}^8$ instead.

At $p=2$ we keep three of the hyperbolic pairs as above and modify the fourth over each field factor $F$ of $K_2$.
Let $\delta$ be a generator of the different of $F/\Q_2$.
By trace duality, $x\mapsto\Tr_{F/\Q_2}(x/\delta)\bmod2$ is a nonzero functional on $\OO_F$.
Since every nonunit $x$ equals $(1+x)-1$, the units span $\OO_F$, and so there is $u\in\OO_F^\times$ with $\Tr_{F/\Q_2}(u/\delta)$ odd.
Let $a=u/\delta$, and in the fourth hyperbolic plane put $v=e+\frac a2f$ and $w=e-\frac a2f$.
Then $h(v,v)=a$, $h(w,w)=-a$ and $h(v,w)=0$.
The lattice $\OO_Fv\oplus\OO_Fw$ is self-dual for the trace pairing because $a\OO_F=\delta^{-1}\OO_F=\OO_F^\vee$, and it is odd because $\Tr_{F/\Q_2}h(v,v)=\Tr_{F/\Q_2}(a)$ is odd.
The other three hyperbolic pairs still force the multiplier ring of $L_2$ to be $R_2$.

By Lemma~\ref{lem:patching}, the resulting lattice $L$ is integral, positive definite, unimodular and odd, and $\OO_K(L)=K\cap\prod_pR_p=R$.
\end{proof}

For multiplicity four we assume that $R=\Z[\alpha]$, where $\alpha$ has minimal polynomial $f$ of degree $d$.

\begin{lemma}\label{lem:codifferent}
If $R=\Z[\alpha]$, then $R^\vee=f'(\alpha)^{-1}R$.
\end{lemma}

\begin{proof}
By Lagrange interpolation, $\Tr_{K/\Q}(\alpha^j/f'(\alpha))$ is $0$ for $0\leq j\leq d-2$ and $1$ for $j=d-1$.
Hence $\Tr_{K/\Q}(P(\alpha)/f'(\alpha))$ is the coefficient of $X^{d-1}$ in $P\bmod f$, which is an integer for $P\in\Z[X]$.
The pairing matrix between the bases $(\alpha^j)_{j<d}$ and $(\alpha^j/f'(\alpha))_{j<d}$ is integral and becomes unitriangular after reversing one basis, so $f'(\alpha)^{-1}R$ is exactly $R^\vee$.
\end{proof}

\begin{lemma}\label{lem:dyadic-generator}
Let $R=\Z[\alpha]$ be a monogenic order in a totally real field $K$.
There is a totally positive $\theta\in R^\vee$ such that $\theta R_2=R_2^\vee$ and the lattice $(R_2,\Tr_{K_2/\Q_2}(\theta xy))$ is odd.
\end{lemma}

\begin{proof}
Let $A=R/2R$.
By Lemma~\ref{lem:codifferent}, the functional $\lambda(\bar x)=\Tr_{K/\Q}(x/f'(\alpha))\bmod2$ on $A$ defines a perfect pairing $(x,y)\mapsto\lambda(xy)$ on $A$; this holds also when $f\bmod2$ is not squarefree.
Write $\bar f=\prod_{i=1}^tP_i^{e_i}$, so that $A=\prod_iA_i$ with $A_i=\F_2[X]/(P_i^{e_i})$ local, and let $\varepsilon_i$ be the idempotent of $A_i$.
Distinct factors are orthogonal, so the restriction $\lambda_i$ of $\lambda$ to $A_i$ is nonzero.
As every nonunit $x$ of $A_i$ equals $(1+x)-1$, the units span $A_i$, so there is $u_i\in A_i^\times$ with $\lambda_i(u_i)=1$ (for some $i$).
Let $\bar g_0\in A^\times$ be a unit with $i$-th component $u_i$, and let $g_0\in R$ be a lift.
Then $\lambda(\bar g_0\varepsilon_i^2)=\lambda_i(u_i)=1$.

Let $\theta=g_0/f'(\alpha)+2n$, where $n$ is a large integer; then $\theta$ is totally positive and $\theta\in R^\vee$.
Since $f'(\alpha)\theta=g_0+2nf'(\alpha)$ reduces to the unit $\bar g_0$ modulo $2$, it is a unit in $R_2$, and so $\theta R_2=f'(\alpha)^{-1}R_2=R_2^\vee$.
Finally, if $x\in R$ lifts $\varepsilon_i$, then
\[
\Tr_{K/\Q}(\theta x^2)\equiv\Tr_{K/\Q}\left(\frac{g_0x^2}{f'(\alpha)}\right)=\lambda(\bar g_0\varepsilon_i^2)=1\pmod2.
\qedhere
\]
\end{proof}

\begin{proposition}\label{prop:seed4}
Let $R$ be a monogenic order in a totally real field $K$, and let $\theta$ be as in Lemma~\ref{lem:dyadic-generator}.
There is an odd positive-definite unimodular lattice $L$ in $V=K^4$, with $h(x,y)=\theta\sum_{i=1}^4x_iy_i$ and $B=\Tr_{K/\Q}h$, such that $\OO_K(L)=R$.
\end{proposition}

\begin{proof}
The form $h$ is positive definite at every real place, and by Lemma~\ref{lem:local-forms} it is hyperbolic at every odd prime.
At an odd prime $p$ take $L_p=\bigperp_{j=1}^2(R_pe_j\oplus R_p^\vee f_j)$; as in the proof of Proposition~\ref{prop:seed8}, $L_p$ is self-dual with multiplier ring $R_p$.
At almost all $p$ we may instead take $\OO_{K,p}^4$, because there $R$ is maximal and $\theta$ and the different are units.
At $p=2$ take $L_2=R_2^4$, which needs no hyperbolicity.
The trace dual of $(R_2,\theta)$ is $\theta^{-1}R_2^\vee=R_2$, so $L_2$ is self-dual, it is odd by Lemma~\ref{lem:dyadic-generator}, and its multiplier ring is $R_2$ because $1\in R_2$.
Now apply Lemma~\ref{lem:patching}.
\end{proof}

\section{The odd unimodular genus}\label{sec:genus}

Let $m\in\{4,8\}$ and $N=md\geq8$.
Let $V_0=\Q^N$ and $L_0=\Z^N$ with the standard scalar product.
By Lemma~\ref{lem:rational-standard}, the lattices of Propositions~\ref{prop:seed8} and~\ref{prop:seed4} lie in rational quadratic spaces isometric to $V_0$.

\begin{lemma}[{\cite[Chapter 15]{CS}, \cite[Theorem 14.12]{Nebe}}]\label{lem:genus}
Every positive-definite odd unimodular lattice of rank $N$ lies in the genus of $I_N$.
\end{lemma}

\begin{proposition}\label{prop:spinor-genus}
For $N\geq8$, the genus of $I_N$ consists of a single proper spinor genus.
\end{proposition}

\begin{proof}
Let $J$ be in the genus of $L_0$, and choose $a_p\in\SO(V_0)(\Q_p)$ with $a_pL_{0,p}=J_p$, and $a_p=1$ for almost all $p$.
(Composing with an integral reflection, we may assume that $a_p$ has determinant $1$.)
Let $K_p^{\SO}=\SO(L_{0,p})$.
We first show that the spinor norms of $K_p^{\SO}$ contain all unit square classes for $p$ odd, and all square classes for $p=2$.

For odd $p$, every nonzero residue is a sum of two squares, since the squares and the residues $c-y^2$ both form sets of size $(p+1)/2$.
Hence every unit square class is the norm of a vector of $L_{0,p}$ of unit norm, and the reflection in such a vector, composed with a reflection in a vector of norm $1$, is an element of $K_p^{\SO}$ with that spinor norm.
For $p=2$, since $N\geq8$ there are integral vectors of norms $1,2,3,5,7$.
The reflection $s_v(x)=x-2B(x,v)B(v,v)^{-1}v$ preserves $L_{0,2}$ when $2/B(v,v)\in\Z_2$, which holds for these norms, and composing with a reflection of norm one we obtain all of $\Q_2^\times/\Q_2^{\times2}$ as spinor norms.

Now let $D$ be the product of the odd primes $p$ for which $v_p(\sn(a_p))$ is odd.
By the four-square theorem there is a rational vector of norm $D$, and composing its reflection with a reflection of norm one gives $\gamma\in\SO(V_0)(\Q)$ with spinor norm $D$.
Then $\sn(\gamma^{-1}a_p)$ is a unit square class at every odd $p$, so we can choose $k_p\in K_p^{\SO}$ with $\sn(\gamma^{-1}a_pk_p)=1$; at the almost all primes where $\gamma$ preserves $L_{0,p}$ and $a_p=1$ we take $k_p=\gamma$.
By the exact sequence of the spin covering, $\gamma^{-1}a_pk_p$ lifts to $\Spin(V_0)(\Q_p)$, so we get $g\in\rho(\Spin(V_0)(\Adele))$ with $g_\infty=1$, where $\rho$ denotes the covering map followed by the standard representation.
Since $g_pL_{0,p}=\gamma^{-1}J_p$ for every $p$, we have $V_0\cap g_f\widehat L_0=\gamma^{-1}J$, and so $J$ is in the proper spinor genus of $L_0$.
\end{proof}

Let $G=\Spin(V_0)$ and $\rho\colon G\to\SO(V_0)\subseteq\SL_N$.
Since the genus of $I_N$ contains finitely many classes, Proposition~\ref{prop:spinor-genus} lets us fix $g_1,\dots,g_s\in\rho(G(\Adele))$ with $g_{j,\infty}=1$ such that the lattices $J_j=V_0\cap g_{j,f}\widehat L_0$ represent all proper isometry classes in the genus.
This set depends only on $N$.

\section{Adelic periods}\label{sec:periods}

As in \cite{ELMW}, let
\[
X=[\rho(G(\Adele))]\subseteq\SL_N(\Q)\backslash\SL_N(\Adele),
\]
where $[x]$ denotes the coset $\SL_N(\Q)x$, and let $\mu_X$ be the invariant probability measure on $X$.
The group $G$ is semisimple, simply connected, and $\Q$-anisotropic because $G(\R)$ is compact.
For $x\in\rho(G(\Adele))$ let $\Lambda(x)=V_0\cap x_f\widehat L_0$.

\begin{lemma}\label{lem:dictionary}
The map $[x]\mapsto[\Lambda(x)]$ from $X$ to the set of proper isometry classes in the genus of $I_N$ is well defined and surjective.
\end{lemma}

\begin{proof}
The completions of $\Lambda(x)$ are $x_pL_{0,p}$, so $\Lambda(x)$ lies in the genus of $I_N$.
If $y=\gamma x$ with $\gamma\in\SL_N(\Q)$, then $\gamma$ preserves the standard form because $x$ and $y$ are orthogonal, so $\gamma\in\SO(V_0)(\Q)$ and $\Lambda(y)=\gamma\Lambda(x)$.
Surjectivity is Proposition~\ref{prop:spinor-genus}.
\end{proof}

Let $(V,h,L)$ be one of the lattices of Section~\ref{sec:seeds}.
Choose a rational isometry $\psi\colon(V,B)\to V_0$, an index $j$, and $\gamma\in\SO(V_0)(\Q)$ with $\gamma\psi(L)=J_j$, and let $T=\gamma\psi$.
The embedding $\eta\colon K\hookrightarrow\End_\Q(V_0)$, $\eta(a)=TaT^{-1}$, takes values in self-adjoint endomorphisms, and $\OO_K(L)=R$ translates into
\begin{equation}\label{eq:exact-transport}
\eta(R)=\eta(K)\cap\End_\Z(J_j).
\end{equation}
Let $H=\Res_{K/\Q}\Spin(V,h)$, and let $\iota\colon H\to\SO(V_0)$ be its action transported by $T$.
The kernel of $\iota$ is finite and central, and $\iota(H)$ centralizes $\eta(K)$.

\begin{lemma}\label{lem:group-hypotheses}
The group $H$ is semisimple, simply connected and $\Q$-anisotropic, and $\iota(H(\Adele))\subseteq\rho(G(\Adele))$.
\end{lemma}

\begin{proof}
Spin groups of nondegenerate quadratic spaces of dimension at least three are semisimple and simply connected (in dimension four, $\Spin\simeq\SL_2\times\SL_2$ over $\Qbar$), and restriction of scalars preserves both properties.
Since $h$ is positive definite at every real place, $H(\R)\simeq\prod_\sigma\Spin(h_\sigma)(\R)$ is compact, so $H$ contains no $\Q$-split torus.
Finally, the identity component of the pullback of the central isogeny $\rho$ along $\iota$ maps onto $H$ by a central isogeny, which is an isomorphism because $H$ is simply connected.
So $\iota=\rho\circ\widetilde\iota$ for a rational homomorphism $\widetilde\iota\colon H\to G$.
\end{proof}

Since $N\geq8$, the group $\SO(V_0)$ is $\Q$-almost simple, so the nontrivial group $\iota(H)$ is not contained in a proper rational factor of $\rho(G)$, as required in \cite[Section 4.1]{ELMW}.

Let $\mathcal D=(H,\iota,g_j)$ and let $Y_{\mathcal D}=[\iota(H(\Adele))g_j]\subseteq X$, with the probability measure $\mu_{\mathcal D}$ obtained by pushing forward the Haar measure on $H(\Q)\backslash H(\Adele)$ along $u\mapsto\iota(u)g_j$.

\begin{proposition}\label{prop:period-stable}
Every point of $Y_{\mathcal D}$ has a representative $x$ such that $\Lambda(x)$ is $\eta(R)$-stable and $\{a\in K:\eta(a)\Lambda(x)\subseteq\Lambda(x)\}=R$.
\end{proposition}

\begin{proof}
Take $x=tg_j$ with $t\in\iota(H(\Adele))$, so that $\Lambda(x)=V_0\cap t_f\widehat J_j$.
Since $\eta(a)$ commutes with $t_f$, we have $\eta(a)\Lambda(x)\subseteq\Lambda(x)$ if and only if $\eta(a)\widehat J_j\subseteq\widehat J_j$, that is, if and only if $\eta(a)J_j\subseteq J_j$.
By \eqref{eq:exact-transport} this happens exactly when $a\in R$.
\end{proof}

\section{Rational maximality}\label{sec:maximality}

In this section $K$ is primitive.
Let $\mathfrak h=d\iota(\Lie H)\subseteq\mathfrak{so}(V_0)$.
Over $\Qbar$ the embeddings of $K$ give an orthogonal decomposition
\[
V_0\otimes\Qbar=\bigoplus_{\sigma\colon K\hookrightarrow\Qbar}V_\sigma,\qquad\dim V_\sigma=m,
\]
where $\eta(a)$ acts on $V_\sigma$ as $\sigma(a)$, and $\iota(H)_{\Qbar}=\prod_\sigma\SO(V_\sigma)$.
Recall that the standard representation of $\SO_m$ is absolutely irreducible for $m\geq3$; in particular, this holds for $m=4$, even though $\mathfrak{so}_4$ is not simple.

\begin{lemma}\label{lem:maximality}
There is no connected algebraic $\Q$-subgroup strictly between $\iota(H)$ and $\SO(V_0)$.
\end{lemma}

\begin{proof}
Over $\Qbar$,
\[
\mathfrak{so}(V_0)_{\Qbar}=\mathfrak h_{\Qbar}\oplus\bigoplus_{\sigma<\tau}V_\sigma\otimes V_\tau,
\]
and each $V_\sigma\otimes V_\tau$ is an irreducible $\mathfrak h_{\Qbar}$-module; summands for different pairs are inequivalent, because different factors act on them nontrivially.
Since $\mathfrak h_{\Qbar}$ is semisimple, a Lie algebra $\mathfrak m$ between $\mathfrak h_{\Qbar}$ and $\mathfrak{so}(V_0)_{\Qbar}$ is the sum of $\mathfrak h_{\Qbar}$ and the summands $V_\sigma\otimes V_\tau$ for $\{\sigma,\tau\}$ in some set $\mathcal P$ of pairs.
For $u,v$ in distinct summands let $D_{u,v}(x)=B(v,x)u-B(u,x)v$; these operators span the summand.
For distinct $\sigma,\tau,\upsilon$ and $u\in V_\sigma$, $v,v'\in V_\tau$, $w\in V_\upsilon$ one checks that $[D_{u,v},D_{v',w}]=B(v,v')D_{u,w}$.
As $B$ is nondegenerate on $V_\tau$, it follows that if $\{\sigma,\tau\},\{\tau,\upsilon\}\in\mathcal P$, then $\{\sigma,\upsilon\}\in\mathcal P$.
So $\mathcal P$ is the set of pairs lying in a common block of some partition of the embeddings of $K$.

If $\mathfrak m$ is defined over $\Q$, this partition is invariant under $\Gamma=\Gal(\widetilde K/\Q)$, where $\widetilde K$ is the normal closure of $K$.
The $\Gamma$-invariant partitions of $\Gamma/\Gal(\widetilde K/K)$ correspond to fields between $\Q$ and $K$, so by primitivity the partition is trivial, and $\mathfrak m$ is $\mathfrak h$ or $\mathfrak{so}(V_0)$.
Since connected groups in characteristic zero are determined by their Lie algebras, the lemma follows.
\end{proof}

\begin{lemma}\label{lem:commutant}
$\End_{\mathfrak h}(V_0)=\eta(K)$.
\end{lemma}

\begin{proof}
Over $\Qbar$ the modules $V_\sigma$ are irreducible and pairwise inequivalent, so by Schur's lemma the commutant of $\mathfrak h_{\Qbar}$ is $\bigoplus_\sigma\Qbar I_{V_\sigma}$, of dimension $d$.
As the commutant is cut out by linear equations over $\Q$, $\dim_\Q\End_{\mathfrak h}(V_0)=d$.
It contains $\eta(K)$, which has dimension $d$.
\end{proof}

Note that Lemma~\ref{lem:commutant} does not use primitivity.

\section{Proof of Theorem~\ref{thm:orders}}\label{sec:proof}

\subsection*{Complexity}
For consistent data $\mathcal D=(H,\iota,g)$ let $r=\dim H$, and let $v_{\mathfrak h}\in\bigwedge^r\mathfrak h\subseteq\bigwedge^r\mathfrak{gl}_N(\Q)$ be nonzero.
Following \cite[Equation (1.1)]{ELMW}, let
\[
\cpl(Y_{\mathcal D})=\prod_v\Bigl\|\bigwedge^r\Ad(g_v^{-1})v_{\mathfrak h}\Bigr\|_v,
\]
where the product is over all places of $\Q$, with the standard norms at the finite places; by the product formula this does not depend on the choice of $v_{\mathfrak h}$.
Let $\mcpl(Y_{\mathcal D})$ be the minimum of $\cpl([M(\Adele)g])$ over the proper connected semisimple $\Q$-subgroups $M$ of $\rho(G)$ containing $\iota(H)$.
By Lemma~\ref{lem:maximality},
\begin{equation}\label{eq:minimal-complexity}
\mcpl(Y_{\mathcal D})=\cpl(Y_{\mathcal D}).
\end{equation}

The following is the case $\Q$ of \cite[Theorem 1.1]{ELMW}; we checked its hypotheses in Lemma~\ref{lem:group-hypotheses} and the paragraph after it.

\begin{theorem}[Einsiedler--Lindenstrauss--Mohammadi--Wieser]\label{thm:ELMW}
Let $G,H$ be semisimple, simply connected, $\Q$-anisotropic groups, with rational homomorphisms $\rho,\iota$ with finite kernels as above, and let $Y_{\mathcal D}\subseteq X$ come from consistent data $\mathcal D=(H,\iota,g)$.
There are constants $A\geq1$ and $C>0$, depending only on $N$, such that for every admissible adelic $C^1$ function $\varphi$ on $X$,
\[
\left|\int_{Y_{\mathcal D}}\varphi\,d\mu_{\mathcal D}-\int_X\varphi\,d\mu_X\right|
\leq
C\,\frac{\cpl(X)^A}{\mcpl(Y_{\mathcal D})^{1/A}}\,\|\varphi\|_{C^1(X)}\lev(\varphi).
\]
\end{theorem}

\subsection*{Large complexity}
Let $\Phi\colon X\to\{0,1\}$ be the indicator function of the set of $[x]$ with $\Lambda(x)\simeq I_N$; it is well defined by Lemma~\ref{lem:dictionary}.
Let $K_f^0=\prod_p\rho^{-1}(\SL_N(\Z_p))\subseteq G(\Af)$ be the level-zero subgroup of \cite[Equation (3.1)]{ELMW}.
Its image preserves $\widehat L_0$, so $\Phi$ is invariant under $\rho(K_f^0)$, and it is invariant under the real group because $\Lambda(x)$ depends only on $x_f$.
Hence $\Phi$ is an admissible $C^1$ function with $\lev(\Phi)=\|\Phi\|_{C^1(X)}=1$.
Let $c_N=\int_X\Phi\,d\mu_X$.
Since $\Phi=1$ on the image of the open set $\rho(G(\R))\rho(K_f^0)$, we have $c_N>0$.

By Theorem~\ref{thm:ELMW} and \eqref{eq:minimal-complexity},
\[
\left|\int_{Y_{\mathcal D}}\Phi\,d\mu_{\mathcal D}-c_N\right|\leq C\cpl(X)^A\cpl(Y_{\mathcal D})^{-1/A}.
\]
Let $B_N=\max\bigl\{1,(2C\cpl(X)^A/c_N)^A\bigr\}$, which depends only on $N$.
If $\cpl(Y_{\mathcal D})>B_N$, then $\int_{Y_{\mathcal D}}\Phi\,d\mu_{\mathcal D}>c_N/2>0$, so $Y_{\mathcal D}$ contains a point $[x]$ with $\Lambda(x)\simeq I_N$.
By Proposition~\ref{prop:period-stable}, $R$ then has an exact integral realization of multiplicity $m$.
Thus:
\begin{equation}\label{eq:large-complexity}
\text{if $R$ has no exact integral realization of multiplicity $m$, then }\cpl(Y_{\mathcal D})\leq B_N.
\end{equation}

\subsection*{Bounded complexity}
Let $v_{\mathfrak h}\in\bigwedge^rM_N(\Z)$ be a primitive integral vector on the Pl\"ucker line of $\mathfrak h$, and let $H_{\mathrm{Pl}}(\mathfrak h)=\prod_v\|v_{\mathfrak h}\|_v=\|v_{\mathfrak h}\|_\infty$ be its height.
For each $j$ let
\[
D_j=\prod_v\max\Bigl\{1,\Bigl\|\bigwedge^r\Ad(g_{j,v})\Bigr\|_{\mathrm{op},v}\Bigr\},
\]
which is finite because $g_{j,p}$ and $g_{j,p}^{-1}$ are integral for almost all $p$.
Since $\|\bigwedge^r\Ad(g_{j,v}^{-1})v_{\mathfrak h}\|_v\geq\|v_{\mathfrak h}\|_v/\max\{1,\|\bigwedge^r\Ad(g_{j,v})\|_{\mathrm{op},v}\}$ at every place,
\begin{equation}\label{eq:height-comparison}
\cpl(Y_{\mathcal D})\geq D_j^{-1}H_{\mathrm{Pl}}(\mathfrak h).
\end{equation}

\begin{proof}[Proof of Theorem~\ref{thm:orders}]
Let $R$ be an order as in part (1) or (2), and use the lattice of Proposition~\ref{prop:seed8} (with $m=8$) or Proposition~\ref{prop:seed4} (with $m=4$), respectively.
Suppose that $R$ has no exact integral realization of multiplicity $m$.
By \eqref{eq:large-complexity} and \eqref{eq:height-comparison},
\[
H_{\mathrm{Pl}}(\mathfrak h)\leq B_N\max_{j\leq s}D_j.
\]
There are finitely many primitive integral vectors of bounded height, so only finitely many subspaces $\mathfrak h\subseteq M_N(\Q)$ can occur.
By Lemma~\ref{lem:commutant} and \eqref{eq:exact-transport},
\[
\eta(R)=\End_{\mathfrak h}(V_0)\cap\End_\Z(J_j).
\]
Since $\mathfrak h$ and $j$ range over finite sets, there are only finitely many possibilities for $\eta(R)$, and hence for $R$ up to isomorphism.
\end{proof}

Note that the order itself, and not just the field, is recovered from $\mathfrak h$; this is what rules out infinitely many exceptional orders of growing index in a fixed field.

\section{Polynomials and decidability}\label{sec:polys}

Let $f\in\Z[X]$ be monic and irreducible with a root $\alpha$, and let $R=\Z[\alpha]$.
If $\eta$ is an exact integral realization of $R$ of multiplicity $m$, then $\eta(\alpha)$ is a symmetric integer matrix, and its characteristic polynomial is $f^m$ because the underlying space has $K$-dimension $m$.
So $m\in S(f)$.
We also need the following theorem of Gy\H{o}ry.

\begin{theorem}[{Gy\H{o}ry \cite{Gyory}; see also \cite[Theorem 4.2 and Corollary 4.3]{EGSurvey}}]\label{thm:gyory}
For every nonzero integer $D$, the monic polynomials $f\in\Z[X]$ with $\disc(f)=D$ fall into finitely many classes under $f(X)\sim f(X+k)$, $k\in\Z$, and representatives of these classes can be computed effectively.
\end{theorem}

\begin{proof}[Proof of Theorem~\ref{thm:polys}]
Since $1,\alpha,\dots,\alpha^{d-1}$ is a basis of $\Z[\alpha]$, we have $\disc(f)=\disc(\Z[\alpha])$.
If $4\notin S(f)$, then $\Z[\alpha]$ has no exact integral realization of multiplicity four, so by Theorem~\ref{thm:orders}(2) it lies in one of finitely many isomorphism classes.
Hence $\disc(f)$ takes only finitely many values for such $f$, and we let $D_d$ be the largest of them.
For the second assertion, note that quintic fields are primitive, and that by Theorem~\ref{thm:gyory} the totally real quintics with discriminant at most $D_5$ fall into finitely many translation classes.
\end{proof}

\begin{proof}[Proof of Theorem~\ref{thm:decide}]
It suffices to consider monic $f$: a nonconstant polynomial whose leading coefficient is not $\pm1$ has no monic power, and if the leading coefficient is $-1$, then $f^m=(-f)^m$ for even $m$, while $m\in S(g)$ implies $2m\in S(g)$.

Translation by $k$ preserves $S(f)$, since $A\mapsto A-kI$ turns a realization of $f^m$ into one of $f(X+k)^m$, and it changes the coefficient $a_{d-1}$ of $X^{d-1}$ by $dk$.
So every translation class has a unique representative with $0\leq a_{d-1}<d$, which we call \emph{normalized}.
Fix $d$, and let $\mathcal E_d$ be the set of normalized totally real irreducible polynomials of degree $d$ that generate primitive fields and are not realizable.
By Theorems~\ref{thm:polys} and~\ref{thm:gyory}, the set $\mathcal E_d$ is finite, and so the following is an algorithm for such inputs: reject if $f$ is not totally real (which can be checked using Sturm's theorem), and otherwise normalize $f$ and reject if and only if the result lies in $\mathcal E_d$.

Now let $f$ be monic of degree at most five.
If $f$ is not totally real, it is not realizable; otherwise factor $f=\prod_if_i^{a_i}$ into distinct monic irreducibles.
If $f$ is an irreducible quintic, we use the algorithm above.
Otherwise every $f_i$ has degree at most four, and by the theorem of Estes and Guralnick \cite{EG} there is a symmetric integer matrix $A_i$ with characteristic polynomial $f_i^{m_i}$ for some $m_i\geq1$.
If $M$ is a common multiple of the $m_i$, the block-diagonal matrix with $Ma_i/m_i$ copies of each $A_i$ has characteristic polynomial $f^M$.
\end{proof}

\section{Remarks and open problems}\label{sec:remarks}

\subsection*{Primitivity}
The following example shows that Theorem~\ref{thm:polys} fails without the primitivity assumption.

\begin{proposition}\label{prop:family}
Let $F(X)=X^6-6X^4+9X^2-3$ and $n_t=107^2t-3$.
For every $t\geq1$ the polynomial $F_t(X)=F(X^2-n_t)$ is irreducible, totally real and not realizable, and $\disc(F_t)\to\infty$ as $t\to\infty$.
\end{proposition}

\begin{proof}
The polynomial $F$ is irreducible by Eisenstein's criterion at $3$, and by McKee \cite[Section 5]{McKee} it is not the minimal polynomial of a symmetric integer matrix.
If $A$ were a symmetric integer matrix with characteristic polynomial $F_t^m$, then $A^2-n_tI$ would be a symmetric integer matrix with characteristic polynomial $F^{2m}$, which is impossible.

Since $F(X)=(X^3-3X)^2-3$, and each of $X^3-3X=\pm\sqrt3$ has three roots in $(-2,2)$, the roots $\beta_1,\dots,\beta_6$ of $F$ satisfy $|\beta_i|<2<n_t$.
Hence the roots $\pm\sqrt{n_t+\beta_i}$ of $F_t$ are real and distinct.

As $F(3)=321=3\cdot107$ and $F'(3)=864\not\equiv0\pmod{107}$, Hensel's lemma gives an embedding $\Q(\beta)\hookrightarrow\Q_{107}$, where $\beta$ is a root of $F$, with $v_{107}(\beta-3)=1$.
Then $v_{107}(\beta+n_t)=v_{107}(\beta-3+107^2t)=1$, so $\beta+n_t$ is not a square in $\Q(\beta)$.
Thus $\sqrt{\beta+n_t}$, which is a root of $F_t$, has degree $12$, and $F_t$ is irreducible.

Finally, the squared difference of the two roots of $F_t$ above $\beta_i$ is $4(n_t+\beta_i)$, and the product of the four squared differences between roots above $\beta_i$ and $\beta_j$ is $(\beta_i-\beta_j)^4$.
Therefore $\disc(F_t)=4^6\disc(F)^2\prod_i(n_t+\beta_i)\to\infty$.
\end{proof}

The fields $\Q(\sqrt{\beta+n_t})$ contain $\Q(\beta)$.
In general, if $\Q\subsetneq E\subsetneq K$, then $\Res_{E/\Q}\SO(\Tr_{K/E}h)$ lies strictly between $\iota(H)$ and $\SO(V_0)$, and $\mcpl(Y_{\mathcal D})$ may stay bounded while $\cpl(Y_{\mathcal D})\to\infty$.
Proposition~\ref{prop:family} shows that this is a real obstruction and not an artifact of the proof.

\subsection*{Effectivity}
Theorem~\ref{thm:ELMW} is effective \cite{ELMW}, and the other steps of the proof can be made effective as well; for instance, $c_N\geq1/(2s\,2^NN!)$, where $s$ is the number of proper classes in the genus of $I_N$.
So an explicit value of $D_5$ could be computed once the constants $A,C$ in Theorem~\ref{thm:ELMW} are made explicit; we have not done this.
Even then, one would still need to decide the realizability of the finitely many quintics with $\disc(f)\leq D_5$.
For a fixed $m$, whether $m\in S(f)$ can be decided by a finite search, because the entries of a realizing matrix are bounded by $\max_i|\alpha_i|$, where the $\alpha_i$ are the roots of $f$.
However, this search never certifies that $S(f)=\varnothing$, and so an explicit algorithm in degree five remains to be found.

\subsection*{Multiplicity two}
We conjecture that in degree five multiplicity two always suffices.

\begin{conjecture}\label{conj:binary}
Every monic totally real irreducible quintic $f\in\Z[X]$ satisfies $2\in S(f)$.
\end{conjecture}

Our method does not apply here: for a binary positive-definite $K$-quadratic space, the special orthogonal group is a torus, and Theorem~\ref{thm:ELMW} concerns semisimple groups.
In computer experiments with $300$ totally real quintics, every search that ran to completion found a symmetric integer $10\times10$ matrix with characteristic polynomial $f^2$.
For example, $f_*(X)=X^5-23X^3+5X^2+8X+1$ is irreducible modulo $3$, and
\[
A_*=
\begin{pmatrix}
-1&0&0&0&0&0&0&0&0&2\\
0&0&1&0&0&1&1&0&0&1\\
0&1&-1&1&1&0&-2&1&1&0\\
0&0&1&3&2&0&0&0&0&0\\
0&0&1&2&1&0&0&0&0&0\\
0&1&0&0&0&2&1&1&0&2\\
0&1&-2&0&0&1&-1&2&1&1\\
0&0&1&0&0&1&2&0&0&1\\
0&0&1&0&0&0&1&0&0&0\\
2&1&0&0&0&2&1&1&0&-3
\end{pmatrix}
\]
satisfies $\det(XI-A_*)=f_*(X)^2$.

\subsection*{Imprimitive fields}
Our results say nothing about imprimitive fields, and even for prime degrees the algorithm in Theorem~\ref{thm:decide} is not uniform in $d$.
It might be possible to handle the intermediate periods by induction on the lattice of subfields of $K$.
We do not know whether there is an algorithm for Bukh's problem that works in all degrees.

\end{document}